\documentclass[11pt,a4paper,reqno]{amsart}
\usepackage[T1]{fontenc}
\usepackage{lmodern}
\usepackage[margin=28mm,top=27mm,bottom=27mm,footskip=11mm]{geometry}
\usepackage{amsmath,amssymb,amsthm,mathtools,microtype}
\usepackage{enumitem}
\usepackage{tikz}
\usetikzlibrary{arrows.meta}
\usepackage[unicode,colorlinks=true,linkcolor=black,citecolor=black,urlcolor=black]{hyperref}

\hypersetup{
  pdftitle={Counterexamples to Naber's conjecture on dimension estimates for sets of mixed tangent cones},
  pdfauthor={Xin Hu, Zhelei Huang, Yutong Liu},
  pdfsubject={Noncollapsed Ricci limit spaces and tangent cones}
}

\numberwithin{equation}{section}

\theoremstyle{plain}
\newtheorem{theorem}{Theorem}[section]
\newtheorem{proposition}[theorem]{Proposition}
\newtheorem{lemma}[theorem]{Lemma}
\newtheorem{corollary}[theorem]{Corollary}

\theoremstyle{definition}

\theoremstyle{remark}
\newtheorem{remark}[theorem]{Remark}

\DeclareMathOperator{\Ric}{Ric}
\DeclareMathOperator{\diam}{diam}
\DeclareMathOperator{\Vol}{Vol}
\DeclareMathOperator{\Tan}{Tan}
\DeclareMathOperator{\tr}{tr}
\DeclareMathOperator{\rk}{rk}
\DeclareMathOperator{\divg}{div}
\DeclareMathOperator{\arsinh}{arsinh}

\newcommand{\R}{\mathbb{R}}
\newcommand{\Z}{\mathbb{Z}}
\newcommand{\HH}{\mathcal{H}}
\newcommand{\dimH}{\dim_{\mathrm{H}}}
\newcommand{\dGH}{d_{\mathrm{GH}}}

\setlist[enumerate]{leftmargin=2.2em,itemsep=3pt,topsep=4pt,label=(\arabic*)}
\allowdisplaybreaks[2]

\title[Counterexamples to Naber's conjecture]{Counterexamples to Naber's conjecture on\\dimension estimates for sets of mixed tangent cones}
\author{Xin Hu}
\address{Xin Hu, School of Mathematical Sciences, Capital Normal University, 105 West Third Ring Road North, Haidian District, Beijing, 100048, China}
\email{huxinhn@foxmail.com}

\author{Zhelei Huang}
\address{Zhelei Huang, School of Mathematical Sciences, Capital Normal University, 105 West Third Ring Road North, Haidian District, Beijing, 100048, China}
\email{2260501005@cnu.edu.cn}

\author{Yutong Liu}
\address{Yutong Liu, School of Mathematical Sciences, Capital Normal University, 105 West Third Ring Road North, Haidian District, Beijing, 100048, China}
\email{2240502084@cnu.edu.cn}
\date{}

\begin{document}

\begin{abstract}
We construct smooth metrics of nonnegative Ricci curvature on $S^3$ whose noncollapsed Gromov--Hausdorff limit $X$ is smooth outside a compact Cantor set $E$ with $\dimH E=1$ and $\HH^1(E)=0$. At every point of $E$, two sequences of rescalings give tangent cones of Euclidean splitting ranks zero and one: a cone over a round two-sphere and the product of a line with a two-dimensional flat cone. Thus Naber's Conjecture~2.16 fails for $n=3$ and $k=0$, although the example satisfies the almost-everywhere conclusions of the rectifiability theory. The construction combines area-preserving deformations of cone links with repeated insertion of rows of small round caps. The local gluing preserves nonnegative Ricci curvature and restores an exact exterior cone, allowing the construction to be iterated infinitely many times. The same limit admits approximation by metrics of strictly positive Ricci curvature on $S^3$. Products with flat tori give counterexamples in every dimension $n\ge3$ at $k=n-3$, with exceptional sets of Hausdorff dimension $n-2$ and zero $\HH^{n-2}$-measure.
\end{abstract}

\maketitle

\setcounter{tocdepth}{1}
\tableofcontents

\section{Introduction}

On a noncollapsed Gromov--Hausdorff limit of Riemannian manifolds with a uniform lower Ricci curvature bound, every tangent cone is a metric cone, yet the tangent cone at a given point need not be unique. The almost-rigidity results of Cheeger and Colding \cite{CC96}, together with Colding's volume convergence theorem \cite{Colding97}, provide the basic tools for passing from smooth manifolds to their metric limits. Cheeger and Colding \cite{CC} developed the resulting structure theory and the dimension estimates for the singular strata. These results describe how much Euclidean symmetry can be found at a point, but they do not force all tangent cones at that point to have the same symmetry.

Let $(X,d)$ be a noncollapsed Gromov--Hausdorff limit of complete Riemannian $n$-manifolds with a uniform lower Ricci curvature bound. A tangent cone at $x\in X$ is a pointed Gromov--Hausdorff limit of $(X,r_j^{-1}d,x)$ for some sequence $r_j\downarrow0$. Every such limit is a metric cone $C(Y)$, where $Y$ is compact and has diameter at most~$\pi$ \cite{CC96,CC}. We write $\Tan(X,x)$ for the collection of tangent cones and $\rk(T)$ for the largest integer $q$ for which $T$ splits isometrically as $\R^q\times Z$. The classical strata are
\[
 \mathcal S_k=\{x\in X:\rk(T)\le k\text{ for every }T\in\Tan(X,x)\},
 \qquad \dimH\mathcal S_k\le k.
\]
The quantifier ``every'' is essential: membership in $\mathcal S_k$ means that no sequence of scales produces a tangent cone with $k+1$ Euclidean directions.

Colding and Naber's work on H\"older continuity \cite{CN12} controls the variation of tangent cones along the interior of a limit minimizing geodesic when they are obtained along a common sequence of scales. Their subsequent construction \cite[Theorem~1.2]{CN} shows that the splitting rank can nevertheless change when one changes the sequence of scales at a fixed point. In particular, a three-dimensional noncollapsed Ricci limit may have a point with both a rank-zero and a rank-one tangent cone. This single-point example raises a further question: how large can the set of such points be?

Naber's Conjecture~2.16 \cite{Naber} predicts that outside an exceptional set of Hausdorff dimension at most $k$, every tangent cone splits off $\R^{k+1}$. Equivalently, the enlarged stratum
\[
 \widehat{\mathcal S}_k
 =\{x\in X:\rk(T)\le k\text{ for some }T\in\Tan(X,x)\}
\]
should satisfy $\dimH\widehat{\mathcal S}_k\le k$ for $0\le k\le n-2$. A single point with different tangent-cone ranks is consistent with this prediction. To contradict it in dimension three at $k=0$, one must obtain a set of such points with positive Hausdorff dimension.

The rectifiability theorem of Cheeger, Jiang, and Naber \cite{CJN} gives a strong almost-everywhere conclusion: $\mathcal S_k$ is $k$-rectifiable, and at $\HH^k$-almost every point of $\mathcal S_k$ every tangent cone splits off $\R^k$. In dimension three this implies $\HH^1(\widehat{\mathcal S}_0)=0$. It does not imply that $\widehat{\mathcal S}_0$ has Hausdorff dimension zero; a set of zero $\HH^1$-measure can still have dimension one. This distinction is the starting point of the present construction.

Related developments concern the topology of low-dimensional Ricci limits. Simon and Topping \cite{ST21}, and McLeod and Topping \cite{MT22}, established manifold regularity in dimension three using Ricci flow. More recently, Bru\`e, Pigati, and Semola \cite{BPS26} proved topological regularity and stability results, including a classification of the homeomorphism types of tangent-cone links at a fixed point in dimension four. These results concern topology, whereas the splitting rank is an isometric invariant. The two cones used below are both homeomorphic to $\R^3$, so their different splitting ranks do not conflict with topological regularity. In another direction, Reiser \cite{Reiser25} constructed further examples of nonhomeomorphic tangent cones at a single point in dimensions at least five. Our concern here is the Hausdorff dimension of a set of points with different splitting ranks in dimension three.

Define
\[
 M_1(X)=\bigl\{x\in X:\exists\,T_0,T_1\in\Tan(X,x),\quad
 \rk(T_0)=0,\quad \rk(T_1)\ge1\bigr\}.
\]
Then $\widehat{\mathcal S}_0=\mathcal S_0\cup M_1(X)$, and $\dimH\mathcal S_0\le0$ by the classical stratification theorem. Thus the three-dimensional case of the conjecture is equivalent to $\dimH M_1(X)\le0$. Since a non-Euclidean tangent cone in a three-dimensional noncollapsed limit cannot occur at a regular point, $\widehat{\mathcal S}_0\subset\mathcal S_1$ and $\dimH\widehat{\mathcal S}_0\le1$. The following theorem attains this upper bound while retaining $\HH^1$-measure zero.

\begin{theorem}\label{main:construction}
There exist smooth metrics $g_i$ on $S^3$ admitting semifree isometric $S^1$-actions, constants $D<\infty$ and $v>0$, and a compact Gromov--Hausdorff limit $(S^3,g_i)\to (X,d)$ such that
\[
 \Ric_{g_i}\ge 0,\qquad \diam(S^3,g_i)\le D,\qquad
 \Vol_{g_i}B_1(p)\ge v\quad\text{for all }p\in S^3\text{ and all }i.
\]
The set $E=M_1(X)$ is a compact Cantor set fixed pointwise by the limiting $S^1$-action, its complement $X\setminus E$ is a smooth Riemannian manifold, and
\[
 \dimH E=1,\qquad \HH^1(E)=0.
\]
Furthermore, there exists $a_\infty\in(1/4,1/2)$ such that for every $x\in E$,
\begin{equation}\label{main:twocones}
 C\bigl(S^2(\sqrt{a_\infty})\bigr)\in\Tan(X,x),\qquad
 \R\times C\bigl(S^1_{2\pi a_\infty}\bigr)\in\Tan(X,x),
\end{equation}
based at the cone vertex and at $(0,o)$ on the singular axis, respectively; here $S^2(s)$ denotes the round two-sphere of radius~$s$, and $S^1_L$ the circle of length~$L$.
\end{theorem}

As verified in Section~\ref{lm:sec-tan}, the two cones in \eqref{main:twocones} have Euclidean splitting ranks $0$ and $1$, respectively, whereas every point of $X\setminus E$ is smooth and has only $\R^3$ as tangent cone. Consequently $\mathcal{S}_0=\emptyset$ and $\widehat{\mathcal{S}}_0=E$, so any exceptional set as in \cite[Conjecture~2.16]{Naber} must contain $E$ and therefore have Hausdorff dimension at least~$1$. In fact, Proposition~\ref{lm:dim} shows that $E$ has measure zero with respect to every logarithmic gauge $r(1+\log(1/r))^A$ ($A\ge 0$). In Section~\ref{main:positive} we deform the sequence $g_i$ via short-time Ricci flow to obtain smooth circle-invariant metrics of strictly positive Ricci curvature on $S^3$ converging to the same space~$X$.

\subsection{Outline of the construction}
By Bishop--Gromov volume monotonicity, all tangent cones at a given point $x\in X$ share the same asymptotic volume density. For $a\in(0,1)$, the round sphere $S^2(\sqrt{a})$ has area $4\pi a$, as does the singular spherical suspension with metric
\[
 d\varphi^2+a^2\sin^2\!\varphi\,d\vartheta^2,\qquad
 0\le\varphi\le\pi,\quad \vartheta\in\R/2\pi\Z.
\]
In cylindrical coordinates $z=U\cos\varphi$ and $\rho=U\sin\varphi$, the metric cone over this suspension is $dz^2+d\rho^2+a^2\rho^2d\vartheta^2$, which is isometric to $\R\times C(S^1_{2\pi a})$. Balls of radius $R$ about the vertex in $C(S^2(\sqrt{a}))$ and in $\R\times C(S^1_{2\pi a})$ therefore have the same volume $\frac{4}{3}\pi a R^3$. Accordingly, in Section~\ref{tr:necksection} we connect the round link to a smooth regularization of the suspension along an area-preserving family of rotational metrics on $S^2$. Using two successive radial transitions in logarithmic scale, Lemma~\ref{tr:neck} builds both an outgoing neck from a round cap to an almost-product cone and a reverse neck returning to an exact round collar. Small losses in the radial slope across these transitions accumulate over infinitely many steps, which we accommodate by letting the area parameter $a_i$ increase slightly with the step~$i$.

\begin{figure}[htbp]
\centering
\begin{tikzpicture}[x=1cm,y=1cm,font=\small,line cap=round]
 \draw[black!65] (-0.25,0)--(6.35,0);
 \draw[black,semithick] (0.06,0) .. controls (0.28,1.22) and (1.42,1.82) .. (3,1.82)
 .. controls (4.58,1.82) and (5.72,1.22) .. (5.94,0);
 \foreach \p in {1.0,2.0,3.0,4.0,5.0}{
   \filldraw[fill=black!10,draw=black] (\p-0.33,0) arc[start angle=180,end angle=0,radius=0.33]--cycle;
   \fill[black!75] (\p-0.11,0) arc[start angle=180,end angle=0,radius=0.11]--cycle;
 }
 \draw[<->,>=Latex] (2,-0.24)--(3,-0.24) node[midway,below] {$d_i$};
 \node at (3,1.28) {local model (scale $S_i$)};
 \draw[-{Latex[length=1.8mm]},thin] (3.48,0.76)--(3.16,0.30);
 \node[anchor=west] at (3.46,0.77) {\footnotesize round collar};
 \node[anchor=west] at (6.55,1.06) {$h_i/d_i=e^{-2T_i}$};
 \node[anchor=west] at (6.55,0.46) {$t_i/h_i=\varepsilon_i$};
\end{tikzpicture}
\caption{Orbit-space schematic of the local model along the fixed axis (bottom edge). Each light semicircle represents the round collar at scale $h_i$, while the dark core of radius $t_i$ is excised at the next step; scale ratios are exaggerated for legibility.}
\label{main:schematic}
\end{figure}
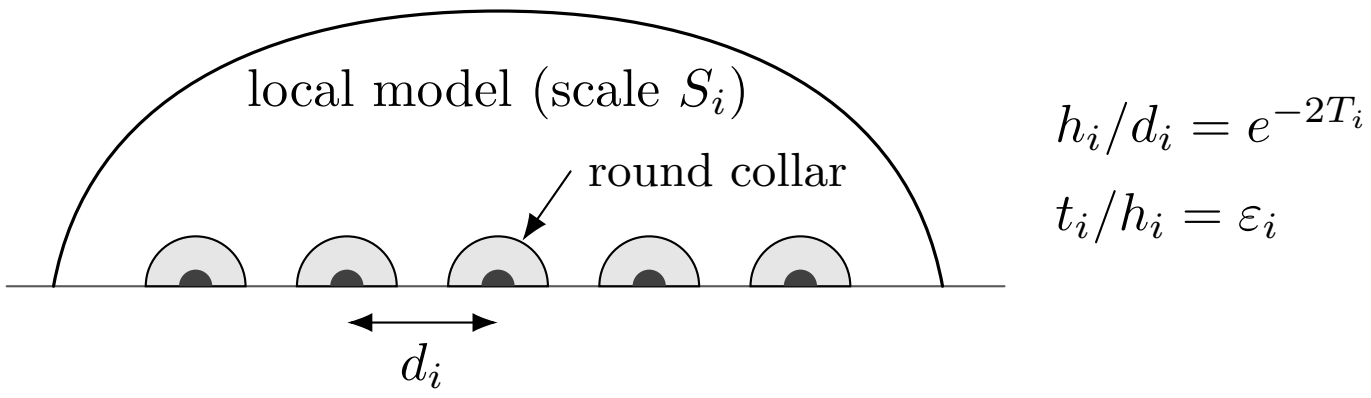

To obtain a one-dimensional exceptional set $E$, at step~$i$ we insert a local model at scale $S_i$ containing a row of $m_i$ caps along the axis of symmetry at spacing $d_i=S_i/(16m_i)$; see Figure~\ref{main:schematic}. Around each cap center, the metric possesses a round collar at scale $h_i=d_i e^{-2T_i}$, and only the much smaller ball of radius $t_i=\varepsilon_i h_i$ is removed at the next step. At scale $d_i$, the row of $m_i$ outgoing necks approximates $\R\times C(S^1_{2\pi a_i})$, but splicing the cone sectors together and terminating the construction past the two ends of the row introduces small negative Ricci curvature errors and breaks the cone structure at unit scale. The main local step, Proposition~\ref{loc:plug} in Section~\ref{loc:construction}, absorbs these errors by conformal deformations and by solving a system of ordinary differential equations beyond the two ends of the cap array, recovering a single exact cone outside a bounded region while leaving all $m_i$ inner round collars untouched.

In Section~\ref{tr:seam}, applying the reverse neck of Lemma~\ref{tr:neck} to that exterior cone produces a round collar whose sphere radius and radial derivative match those on the boundary of an excised $t_{i-1}$-ball from the previous step, allowing recursive isometric $C^\infty$ gluing. Section~\ref{lm:sec-limit} establishes Gromov--Hausdorff convergence to $X$ and shows via length-quotient spaces that the region obtained from any stage-$i$ ball after all subsequent replacements has intrinsic diameter $O(t_i)$. Since $t_i\ll h_i\ll d_i$, each point $x\in E$ stays close enough to its stage-$i$ cap centers for rescalings by $h_i^{-1}$ and $d_i^{-1}$ about $x$ itself to converge to the two cones in \eqref{main:twocones} (Section~\ref{lm:sec-tan}). Choosing $m_i$ to grow rapidly relative to the logarithmic neck lengths ($\log m_i\sim i^{16}$ versus $T_i=O(i^2\log^2 i)$) yields $\dimH E=1$ together with $\HH^1(E)=0$ in Section~\ref{lm:sec-dim}.

\subsection{Organization of the paper}
Section~\ref{tr:necksection} constructs the area-preserving link family and the radial necks. Section~\ref{loc:construction} carries out the local gluing construction, and Section~\ref{tr:seam} uses it to construct the sequence of metrics on $S^3$ iteratively. Sections~\ref{lm:sec-limit}--\ref{lm:sec-dim} establish convergence, identify the two tangent cones, and compute the size of the exceptional set. Section~\ref{main:positive} gives approximation by metrics of positive Ricci curvature. Finally, Section~\ref{product:section} proves the flat-torus product corollary in every dimension $n\ge3$.

\subsection*{Research strategy and use of AI tools}
At the outset of this project, a direct proof of Naber's Conjecture~2.16 appeared to us to present substantial difficulties. We therefore pursued a counterexample in dimension three. The conjecture is a universal statement: a three-dimensional counterexample already disproves it, and taking a product with a flat $(n-3)$-torus gives a counterexample in every dimension $n\ge3$, at the index $k=n-3$. This observation motivated our focus on the three-dimensional construction; the product argument is given in Corollary~\ref{product:cor}.

The core construction of the three-dimensional counterexample in this paper was generated using the AI tool GPT-6.2; it was not independently devised by the authors.

\section{Area-preserving link metrics and warped-product necks}
\label{tr:necksection}

Throughout the paper, $c$ and $C$ denote positive constants independent of the step index~$i$ and of the number of caps~$m$; their values may change from line to line. We write $u\asymp v$ to mean $cv\le u\le Cv$, and $O_R(\cdot)$, $C_R$, etc.\ when constants depend on an auxiliary parameter~$R$. Recall that an action of $S^1$ is \emph{semifree} if all stabilizers outside the fixed-point set are trivial.

Fix $a\in[1/4,1/2]$, let $x\in[-1,1]$ and $\vartheta\in\R/2\pi\Z$, and set $t=1-x^2$. Any smooth function $P:[-1,1]\to\R$ that is positive on $(-1,1)$ and satisfies $P(\pm 1)=0$ and $P_x(\pm 1)=\mp 2$ defines a smooth $S^1$-invariant metric on $S^2$,
\begin{equation}\label{tr:link}
 g_P=a\bigl(P^{-1}dx^2+P\,d\vartheta^2\bigr),\qquad
 d\mu_P=a\,dx\,d\vartheta,\qquad K(P)=-\frac{P_{xx}}{2a}.
\end{equation}
To check smoothness at the north pole $x=1$, write $1-x=\sigma^2$ and $P(x)=(1-x)H(1-x)$ with $H(0)=2$; the meridian arclength $u=\int_x^1\sqrt{a/P}\,dy$ is then a smooth odd function of $\sigma$ with $du/d\sigma|_{\sigma=0}=\sqrt{2a}>0$, so $\sigma$ is a smooth odd function of $u$, $1-x=u^2/(2a)+O(u^4)$ is smooth and even in~$u$, and $\sqrt{aP}=\sigma\sqrt{aH(\sigma^2)}$ extends as a smooth odd function of $u$ with unit derivative at $u=0$. The south pole $x=-1$ is analogous, with smooth dependence on any auxiliary parameters, and away from the poles the Gaussian curvature formula $K=-(\sqrt{aP})_{uu}/\sqrt{aP}$ reduces to \eqref{tr:link}. Every link $g_P$ in this class has total area $4\pi a$.

Let $J\ge 2$, set $\varepsilon=e^{-J}$ and $w_0=\varepsilon^2$, and define the link profiles
\begin{align}
 P^-&=t, &P_w&=at+(1-a)\frac{tw}{w+t}, & P^+&=P_{w_0},
 \label{tr:profiles}\\
 P_\diamond&=\tfrac{1}{2}P^-+\frac{1}{4J}\int_{w_0}^{1}P_w\,\frac{dw}{w},
 &P_{\mathrm{end}}&=P^++w_0(P_\diamond-P^+).\nonumber
\end{align}
Each profile in \eqref{tr:profiles} satisfies $at\le P\le t$ together with the boundary conditions above. Notice that $g_{P^-}$ is the round metric of radius $\sqrt{a}$, whose curvature is $K(P^-)=1/a\in[2,4]$. For $w_0\le w\le 1$, differentiating twice with respect to $x$ gives
\[
 K(P_w)-1=\frac{1-a}{a}
   \left(\frac{w^2}{(w+t)^2}+
         \frac{4x^2w^2}{(w+t)^3}\right)\ge 0.
\]
Set $D=K(P_\diamond)-1$. Uniformly for $a\in[1/4,1/2]$ and $J\ge 2$, we have
\begin{equation}\label{tr:buffer}
 D\ge c+\frac{cx^2}{J(t+w_0)},\qquad
 |\Psi|\le Ct,\qquad \frac{|\Psi_x|^2}{t}\le CJD
 \quad\text{for }\Psi=P_\diamond-P^\pm.
\end{equation}
Indeed, in $P_\diamond$ the term $\frac{1}{2}P^-$ contributes $\frac{1}{2}(K(P^-)-1)=\frac{1-a}{2a}\ge\frac{1}{2}$ to $D$. When $v=\max(t,w_0)\le 1/2$, integrating $K(P_w)-1$ over $w\in[v,2v]\subset[w_0,1]$ yields the second term in the lower bound for $D$, whereas for $v>1/2$ that term is already absorbed by the constant~$c$. Moreover, every profile satisfies $\partial_t P|_{t=0}=1$ and $\partial_t P_w=a+(1-a)w^2/(w+t)^2$, whence $|\Psi_x|\le C|x|\min(1,t/w_0)$, from which \eqref{tr:buffer} follows.

\begin{lemma}\label{tr:neck}
There exist universal constants $b_0>0$ and $C_0<\infty$ with the following property. Let $0<b\le b_0$, $\varepsilon=e^{-J}\le b^2$ with $J\ge 2$, and $h_0>0$, and set
\begin{equation}\label{tr:schedule}
 \begin{aligned}
 T_1&=C_0J/b,& T_2&=C_0J^2/b,& T&=T_1+T_2,\\
 p_{\mathrm{in}}&=1-2\varepsilon+2b,&
 \lambda&=1-2\varepsilon+b\varepsilon^2.
 \end{aligned}
\end{equation}
Then there exists a smooth metric $G=dr^2+A(r)^2g_{P(r)}$ on $[0,\infty)\times S^2$, closing up smoothly at $r=0$, such that $\Ric_G\ge 0$ and:
\begin{enumerate}
\item On $\varepsilon^2 h_0\le r\le h_0$, the link is round ($P=P^-$) and $A'(r)=p_{\mathrm{in}}$.
\item The link varies only on $h_0\le r\le h_0 e^T$, and for all $r\ge h_0 e^T$ one has $P(r)=P_{\mathrm{end}}$ and $A(r)=\lambda(r+d_0)$ for a constant $0\le d_0\le C h_0 e^T$.
\end{enumerate}
Conversely, given any collar $dr^2+A(r)^2g_{P_{\mathrm{end}}}$ with $A(r)=qr$, where $q=(1-\gamma)\lambda$ and $0\le\gamma\le 1/4$, there is a smooth outward continuation with $\Ric\ge 0$ over a logarithmic radial interval of length~$T$ that terminates in an exact round collar $dr^2+w(r)^2 g_{S^2(1)}$ of constant slope $w'(r)=\sqrt{a}\,[q-b(2-\varepsilon^2)]$.
\end{lemma}

\begin{proof}
Set $s=\log(r/h_0)$, using a dot for $d/ds=r\,d/dr$ and a prime on $A$ for $d/dr$, so that $\dot{A}'=rA''$. The trace-free logarithmic derivative of $g_{P(r)}$ and the shape operator of the slice $\{r=\text{const}\}$ are
\[
 V=\tfrac{1}{2}g_P^{-1}\dot{g}_P=\operatorname{diag}(-u,u),\qquad
 u=\frac{\dot{P}}{2P},\qquad L=\frac{A'}{A}I+\frac{V}{r}.
\]
Writing $\Ric^{\top}$ for the tangential Ricci endomorphism and measuring the mixed Ricci one-form $\Ric_{r\perp}=\Ric(\partial_r,\cdot)$ in the full slice metric $A^2 g_P$, the Riccati, Codazzi, and Gauss equations give
\begin{align}
 r^2\Ric_{rr}
    &=-2(r/A)\dot{A}'-\tr(V^2),\nonumber\\
 r^4|\Ric_{r\perp}|^2
    &=(r/A)^2\frac{(\dot{P}_x)^2}{4aP},\label{tr:ric}\\
 r^2\Ric^{\top}
    &=\Bigl[(r/A)^2\bigl(K(P)-(A')^2\bigr)-(r/A)\dot{A}'\Bigr]I
       -\dot{V}-\Bigl(\frac{2rA'}{A}-1\Bigr)V.\nonumber
\end{align}
Here the mixed equation uses $(\divg_{g_P}V)_x=-u_x-uP_x/P=-\dot{P}_x/(2P)$ and $(\divg_{g_P}V)_\vartheta=0$. Along any linear path $P=P^\pm+\beta\Psi$, the estimates \eqref{tr:buffer} yield
\[
 |V|\le C|\dot{\beta}|,\qquad
 |\dot{V}|\le C(|\ddot{\beta}|+\dot{\beta}^2),\qquad
 r^4|\Ric_{r\perp}|^2\le CJ\dot{\beta}^2 D
\]
whenever $A/r$ stays within fixed positive bounds. After shrinking $b_0$ if necessary, all choices of the radial slope $A'$ below remain in $[1/2,2]$; integrating from $A(0)=0$ in the outgoing neck, or from $A(r)=qr$ in the reverse neck, ensures $c\le A/r\le C$ throughout.

On the first logarithmic interval $0\le s\le T_1$, we set $P=P^-+\beta(P_\diamond-P^-)$ with $\beta(s)=\chi(s/T_1)^2$, where $\chi:\R\to[0,1]$ is a fixed smooth nondecreasing cutoff vanishing on $(-\infty,1/4]$ and equal to~$1$ on $[3/4,\infty)$. We prescribe $\dot{A}'=-(b/T_1)\kappa(s/T_1)$ for a smooth bump $\kappa\ge 0$ supported in $(1/8,7/8)$ with $\int_0^1\kappa=1$ and $\kappa\ge c>0$ on $[1/4,3/4]$, so that $A'$ decreases from $p_{\mathrm{in}}$ to $1-2\varepsilon+b$. Because $K(P)$ is linear in $P$ and $K(P^-)=1/a\ge 2$, we have both $K(P)-1\ge c$ and $K(P)-1\ge\beta D$. Using $|\ddot{\beta}|\le C/T_1^2$ and $\dot{\beta}^2\le C\beta/T_1^2$, we obtain on $[T_1/4,3T_1/4]$
\[
 r^2\Ric_{rr}\ge \frac{cb}{T_1},\qquad
 r^2\Ric^{\top}\ge c(K-1)I,\qquad
 r^4|\Ric_{r\perp}|^2\le \frac{CJ(K-1)}{T_1^2},
\]
provided $b_0$ is chosen small first and $C_0$ large afterward. Since $bT_1=C_0 J$, Cauchy--Schwarz shows that $\Ric_G\ge 0$ on $[T_1/4,3T_1/4]$ for $C_0$ sufficiently large; outside $[T_1/4,3T_1/4]$ the link is stationary ($\dot{\beta}=0$), $A''\le 0$, and $K(P)\ge(A')^2$ directly.

On the second interval $T_1\le s\le T$, fix a smooth nondecreasing function $\zeta:[0,1]\to[0,1]$ equal to~$0$ near~$0$ and to~$1$ near~$1$, and set
\[
 \beta(s)=\exp\bigl[-2J\zeta\bigl((s-T_1)/T_2\bigr)\bigr],\qquad
 P=P^++\beta(P_\diamond-P^+),\qquad A'=1-2\varepsilon+b\beta.
\]
Near $s=T_1$ this matches $P\equiv P_\diamond$ and $A'\equiv 1-2\varepsilon+b$ identically. Along $[T_1,T]$ we have $-\dot{A}'=b|\dot{\beta}|$, $K(P)-1\ge\beta D\ge c\beta$, and
\[
 |\dot{\beta}|\le C\frac{J}{T_2}\beta,\qquad
 |\ddot{\beta}|\le C\Bigl(\frac{J}{T_2}\Bigr)^2\beta.
\]
Shrinking $b_0$ once more so that $b\beta$ is absorbed by $\frac{1}{2}c\beta$ while the $-2\varepsilon$ term in $A'$ dominates when $\beta$ is small gives $K(P)-(A')^2\ge c(K-1+\varepsilon)$. Consequently $r^2\Ric^{\top}\ge c(K-1+\varepsilon)I$ and $r^2\Ric_{rr}\ge cb|\dot{\beta}|$, while $r^4|\Ric_{r\perp}|^2\le CJ(\dot{\beta}^2/\beta)(K-1)$. Because $J|\dot{\beta}|/\beta\le CJ^2/T_2=Cb/C_0$, taking $C_0$ large ensures $\Ric_G\ge 0$ wherever $\dot{\beta}\ne 0$, and when $\dot{\beta}=0$ the mixed and radial entries vanish while $r^2\Ric^{\top}>0$.

To close the cap on $0\le r\le\varepsilon^2 h_0$, we keep $P=P^-$ and set $A(0)=0$, letting $A'(r)$ decrease smoothly from $1/\sqrt{a}$ to $p_{\mathrm{in}}$ while remaining constant near both ends; then $A(r)\sqrt{a}=r$ near $r=0$, so the metric is Euclidean near the origin, and $A''\le 0$ with $K(P^-)=1/a\ge(A')^2$ throughout. Note that by our support condition on $\kappa$, the round link and slope $p_{\mathrm{in}}$ in fact persist up to $r=h_0 e^{T_1/8}$. Beyond $s=T$, $P\equiv P_{\mathrm{end}}$ and $A'\equiv\lambda$, and integrating $A'\in[\lambda,1/\sqrt{a}]$ gives $A(r)=\lambda(r+d_0)$ with $0\le d_0\le C h_0 e^T$. In particular, when $h_0=l e^{-2T}$, the entire region $r\le h_0 e^T$ has diameter at most $Cl e^{-T}$ and shifted cone radius $r+d_0\asymp l e^{-T}$ at its outer boundary.

For the reverse neck, starting at $r=r_1$ where $A(r)=qr$ and $P=P_{\mathrm{end}}$, let $s=\log(r/r_1)$. On $0\le s\le T_2$ we run the exponential profile in reverse, increasing $\beta$ from $w_0$ to~$1$ while setting $A'=q-b(\beta-w_0)$, so that $-\dot{A}'=b|\dot{\beta}|$ and $A'\le q\le\lambda\le 1-\varepsilon$. On $T_2\le s\le T_1+T_2$ we reverse the squared cutoff from $P_\diamond$ back to $P^-$ and decrease $A'$ by a further~$b$ using the reflected bump function $\kappa$. The same block estimates show $\Ric\ge 0$ on both intervals, all joins have open collars where the profiles are constant, and since $g_{P^-}=a\,g_{S^2(1)}$, the resulting round sphere radius $w(r)=\sqrt{a}\,A(r)$ has constant derivative $\sqrt{a}\,[q-b(2-\varepsilon^2)]$.
\end{proof}

\begin{lemma}\label{tr:frozen}
In the outer cone of Lemma~\ref{tr:neck}, set $U=r+d_0$ and write $dU^2+\lambda^2 U^2 g_{P_{\mathrm{end}}}$ in polar arclength coordinates on the link as $dU^2+U^2\bigl(d\varphi^2+v(\varphi)^2 d\vartheta^2\bigr)$ for $0\le\varphi\le\ell$. Uniformly for $a\in[1/4,1/2]$,
\[
 \pi-\ell\asymp\varepsilon,\qquad
 |v(\varphi)-a\sin\varphi|\le C\varepsilon,
\]
and on every fixed compact subinterval of $(0,\ell)$ the difference $v(\varphi)-a\sin\varphi$ is $O(\varepsilon)$ in $C^k$ for each~$k\ge 1$. Moreover, in Euclidean half-plane coordinates $(z,\rho)=U(\cos\varphi,\sin\varphi)$ measured from either pole, the fiber radius $F(z,\rho)=Uv(\varphi)$ satisfies on $\{z>0,\ \rho>0\}$
\begin{equation}\label{tr:frozenbounds}
 \nabla^2 F\preceq 0,\qquad c\rho\le F\le\rho,\qquad
 c\le F_\rho\le 1,\qquad
 0\le F_z\le C\min(\varepsilon,\rho/z).
\end{equation}
\end{lemma}

\begin{proof}
Writing $x=\cos\theta$ with $\theta\in[0,\pi]$, we have $\varphi(\theta)=\lambda\sqrt{a}\int_x^1 P_{\mathrm{end}}(y)^{-1/2}\,dy$ and $v(\varphi)=\lambda\sqrt{a P_{\mathrm{end}}(x)}$. Since $0\le P_{\mathrm{end}}(y)-a(1-y^2)\le C\min(1-y^2,w_0)$ and
\[
 \int_{-1}^{1}(1-y^2)^{-1/2}\min\Bigl\{1,\frac{w_0}{1-y^2}\Bigr\}\,dy
 \le C\sqrt{w_0}=C\varepsilon,
\]
it follows that $|\varphi-\theta|\le C\varepsilon$; together with $\ell=\varphi(\pi)\le\lambda\pi$ (as $P_{\mathrm{end}}\ge at$) this gives $\pi-\ell\asymp\varepsilon$ and $|v(\varphi)-a\sin\varphi|\le C\varepsilon$. Away from $x=\pm 1$, each fixed derivative of $P_{w_0}-at$ is $O(w_0)$ while $P_\diamond$ has bounded derivatives, which yields the interior $C^k$ estimates.

Because the rescaled link $\lambda^2 g_{P_{\mathrm{end}}}$ has Gaussian curvature $K(P_{\mathrm{end}})/\lambda^2\ge 1$, the warping profile satisfies $v''+v\le 0$. In the flat $(z,\rho)$-plane, $\nabla^2 F$ has radial eigenvalue~$0$ and angular eigenvalue $(v''+v)/U\le 0$. Along each ray $\{z=\text{const}>0\}$, $F_\rho$ decreases from $\lim_{\varphi\downarrow 0}v'(\varphi)=1$ to $F_\rho|_{z\downarrow 0}=v(\pi/2)\ge c$, which also implies $c\rho\le F\le\rho$. Next, $\partial_\varphi(F_z)=\partial_\varphi(v\cos\varphi-v'\sin\varphi)=-(v+v'')\sin\varphi\ge 0$, so on $[0,\pi/2]$ the derivative $F_z$ increases from $0$ at $\varphi=0$ to $-v'(\pi/2)=O(\varepsilon)$ at $\varphi=\pi/2$. Combining this with Euler's homogeneity relation $zF_z=F-\rho F_\rho\le\rho$ gives $0\le F_z\le C\min(\varepsilon,\rho/z)$. By symmetry of $P_{\mathrm{end}}$ under $x\mapsto -x$, the same bounds hold relative to $\varphi\mapsto\ell-\varphi$.
\end{proof}

\section{The local gluing construction}\label{loc:construction}

We now assemble a large number of copies of the outgoing neck from Lemma~\ref{tr:neck} along a single axis segment. Write $h=\lambda^2 g_{P_{\mathrm{end}}}$ for the terminal link of total meridian length $\ell$, so that the exterior cone of Lemma~\ref{tr:neck} is $dU^2+U^2 h=dU^2+U^2(d\varphi^2+v(\varphi)^2d\vartheta^2)$. Denoting by $F(t,\rho)=Uv(\varphi)$ the fiber radius in the northern quadrant $(t,\rho)=U(\cos\varphi,\sin\varphi)$ (where $t>0$ now stands for axial distance from a cone vertex), we record from Lemma~\ref{tr:frozen} that
\begin{equation}\label{loc:f}
 \nabla^2 F\preceq 0,\qquad c\rho\le F\le\rho,\qquad
 c\le F_\rho\le 1,\qquad 0\le F_t\le C\min\{\varepsilon,\rho/t\},
\end{equation}
with the southern quadrant obtained by reflection. All constants throughout this section are uniform for $a\in[1/4,1/2]$.

\begin{proposition}\label{loc:plug}
Let $m$ be a sufficiently large integer and set
\[
 l=(16m)^{-1},\qquad h_0=l e^{-2T},\qquad
 \tau=\varepsilon\bigl[1+\log\bigl(2/(\varepsilon l)\bigr)\bigr].
\]
With the parameters of Lemma~\ref{tr:neck}, if $J$ is sufficiently large and $\tau$ is sufficiently small, there exists a complete smooth $S^1$-invariant metric on $\R^3$ with $\Ric\ge 0$ satisfying:
\begin{enumerate}
\item Along the fixed axis there are $m$ centers $z_1<\dots<z_m$ in $(-1/16,1/16)$ spaced by $z_{j+1}-z_j=l$. Each center retains an isometric copy of the round cap and full outgoing neck of Lemma~\ref{tr:neck} at scale $h_0$; the transition region up to the start of its exterior cone has diameter at most $Cl e^{-T}$, and any curve leaving that region through its concentric half-disk of cone radius $l/5$ has length at least~$cl$.
\item Outside a bounded set, the metric in a shifted radial coordinate $s$ is isometric to the exact cone $ds^2+s^2(1-\gamma)^2 h$, where $\gamma=C_*\tau$ for a universal constant $C_*$ chosen prior to $a,l,\varepsilon$, and this exact cone region begins at a radius $s\in[c,R_*]$ with $R_*$ universal.
\item Let $Y_a=\R\times C(S^1_{2\pi a})$ with basepoint on its singular axis. There is a universal $c_0>0$ such that for every $s\in[l,c_0]$ and every center $z_j$, the rescaled closed ball $\bigl(\overline{B}_s(z_j),s^{-1}d,z_j\bigr)$ lies within pointed Gromov--Hausdorff distance $C(\varepsilon+\tau+e^{-T})$ of the unit ball in $Y_a$; moreover, for any fixed $R\ge 1$ with $Rl\le c_0$, the ball of radius $Rl$ rescaled by $l^{-1}$ lies within $C_R(\varepsilon+\tau+e^{-T})$ of the $R$-ball in $Y_a$.
\end{enumerate}
\end{proposition}

\begin{proof}
We consider $S^1$-invariant metrics on $\R^3$ whose orbits are orthogonal to the quotient half-plane. Off the fixed axis, these have the form $g=g_B+f^2 d\vartheta^2$ ($\vartheta\in\R/2\pi\Z$) over the orbit half-plane $B=\{(z,\rho):\rho\ge 0\}$. Writing $e_\vartheta=f^{-1}\partial_\vartheta$, its Ricci tensor decomposes as
\begin{equation}\label{loc:ric}
 \Ric_g|_{TB}=K_B g_B-f^{-1}\nabla^2_B f,\qquad
 \Ric_g(e_\vartheta,e_\vartheta)=-f^{-1}\Delta_B f,\qquad
 \Ric_g(TB,e_\vartheta)=0,
\end{equation}
where $K_B$ is the Gaussian curvature of $g_B$. The construction below changes only $g_B$ and $f$, so no mixed base--fiber terms are introduced.

Place the centers symmetrically at $z_j=(j-\frac{m+1}{2})l$ for $1\le j\le m$, so that $|z_j|<1/32$. Around $z_j$ write $(z-z_j,\rho)=U(\cos\theta,\sin\theta)$ with $\theta\in[0,\pi]$, and reparametrize the polar angle by $\varphi(\theta)=\theta-(\pi-\ell)\eta(\theta)$, where $\eta:[0,\pi]\to[0,1]$ is a fixed smooth nondecreasing function equal to~$0$ near~$0$ and to~$1$ near~$\pi$. For small $\varepsilon$, $\varphi:[0,\pi]\to[0,\ell]$ is a diffeomorphism; in $(U,\theta)$ coordinates the conical base metric is $dU^2+U^2(\partial_\theta\varphi)^2 d\theta^2$, which near both $\theta=0$ and $\theta=\pi$ coincides with the flat metric $dz^2+d\rho^2$ while the fiber radius there equals $F(|z-z_j|,\rho)$. We keep each cap and its conical sector unchanged for $U\le l/4$, and on the annulus $l/4\le U\le l/3$ we use a fixed smooth cutoff in $U/l$ to interpolate both the base metric and the fiber radius to a common planar model.

To define this planar model, choose an even smooth function $B(z)$ that agrees with $|z-z_j|$ on $l/8\le|z-z_j|\le l/3$ for each~$j$, rounds off each V-shaped minimum inside $|z-z_j|<l/8$, bends smoothly with $B''\le 0$ between adjacent cells as $B'$ drops from $+1$ to $-1$, and similarly bends with $B''\le 0$ past the two end cells so that $B'$ reaches~$0$ and $B(z)$ levels off at a constant value $b_l\asymp l$. Scaling a fixed template gives $|\partial_z^k B|\le C_k l^{1-k}$. Outside the disks $\{U\le l/3\}$ at low heights we take the flat base $dz^2+d\rho^2$ with fiber radius $F(B(z),\rho)$, and across the strip $l\le\rho\le 2l$ we cut the fiber radius off smoothly to $a\rho$. Wherever $B''(z)\le 0$, \eqref{loc:f} implies that the Euclidean Hessian of $F(B(z),\rho)$ is negative semidefinite:
\begin{equation}\label{loc:compose}
 \nabla^2\bigl[F(B(z),\rho)\bigr]=
   \operatorname{diag}(B',1)^*(\nabla^2 F)\operatorname{diag}(B',1)
   +F_t B''\,dz^2\preceq 0.
\end{equation}
The intervals $|z-z_j|<l/8$ where $B''>0$ lie well inside the retained disks $\{U\le l/4\}$ at low heights and are only exposed once $\rho\ge cl$. Near the axis segments of the gluing annuli $l/4\le U\le l/3$ the cone and planar descriptions already coincide on open neighborhoods, while away from the axis Lemma~\ref{tr:frozen} shows that both differ from the product metric $d\rho^2+dz^2+(a\rho)^2 d\vartheta^2$ by $O(\varepsilon)$ in rescaled $C^2$ norm. Thus there are universal constants $0<\delta_1<\delta_2\ll 1$ such that the metric $g$ prior to conformal rescaling has $\Ric_g\ge 0$ for $\rho\le\delta_2 l$, satisfies $\Ric_g\ge -C\varepsilon l^{-2}g$ on $\delta_2 l\le\rho\le 2l$, and lies within $O_{\delta_1}(\varepsilon)$ in rescaled $C^2$ of $d\rho^2+dz^2+(a\rho)^2 d\vartheta^2$ throughout $\delta_1 l\le\rho\le 4l$, uniformly in~$m$.

Recall that in dimension three a conformal change $e^{-2u}g$ transforms the Ricci tensor by
\begin{equation}\label{loc:conformal}
 \Ric_{e^{-2u}g}
 =\Ric_g+\mathcal{L}_g u+du\otimes du-|du|^2 g,\qquad
 \mathcal{L}_g u:=\nabla^2 u+(\Delta u)g.
\end{equation}
Integrating a smooth nonnegative bump twice, we choose $u(\rho)$ vanishing for $\rho\le\delta_1 l$, satisfying $u',u''\ge 0$ on $[\delta_1 l,3l]$ with $u''\ge K\varepsilon/l^2$ on $[\delta_2 l,2l]$, and having constant derivative $u'(\rho)=c_1\asymp K\varepsilon/l$ on $[3l,4l]$ (and above). On $[\delta_1 l,4l]$, rescaled $C^2$ closeness to the product metric—for which $\nabla^2\rho$ has eigenvalues $0,0,1/\rho$—gives $\mathcal{L}_g\rho\succeq (c/l)g$. Hence $\mathcal{L}_g u$ contributes at least $K\varepsilon/l^2$ from $u''$ on $[\delta_2 l,2l]$ and at least $(c/l)u'$ everywhere on the support of $u'$, dominating both the $-C\varepsilon l^{-2}g$ curvature error and the $-|du|^2 g$ term once $K$ is fixed sufficiently large and $\varepsilon$ is small relative to~$K$. The rescaled metric $e^{-2u}g$ therefore has $\Ric\ge 0$ up to $\rho=4l$ and leaves each inner neck core (of radius $O(l e^{-T})\ll\delta_1 l$) completely unchanged.

Beyond the ends of the row, $B(z)\equiv b_l$; set $F_0(\rho)=F(b_l,\rho)$. Before letting the transition vary with~$z$, consider for each constant parameter $p\in[0,1]$ a smooth cutoff $\chi(\rho/l)$ equal to~$0$ for $\rho\le l$ and to~$1$ for $\rho\ge 2l$, and define
\[
 H_p(\rho)=F_0(\rho)+p\chi(\rho/l)\bigl(a\rho-F_0(\rho)\bigr),\qquad
 g_p=e^{-2pu(\rho)}\bigl(d\rho^2+dz^2+H_p(\rho)^2 d\vartheta^2\bigr).
\]
Outside $[l,2l]$, $H_p$ is a convex combination of concave functions, while on $[l,2l]$ the negative Ricci error before multiplying by $e^{-2pu}$ is at most $Cp\varepsilon/l^2$. Applying \eqref{loc:conformal} with $pu$ in place of~$u$ gives $\Ric_{g_p}\ge 0$ for every $p\in[0,1]$, because the linear terms $\mathcal{L} (pu)$ and $\Ric$ scale like~$p$ whereas $|d(pu)|^2$ scales like~$p^2\le p$.

For each fixed $p\in[0,1]$, introduce the normal height $w=\int_0^\rho e^{-pu(s)}\,ds$, so that $g_p=dw^2+A(w)^2 dz^2+f(w)^2 d\vartheta^2$ with $A=e^{-pu}$ and $f=AH_p$. On the affine collar $\rho\ge 3l$ where $\chi\equiv 1$ and $u'\equiv c_1$, primes denoting $d/dw$ give
\[
 A'=-pc_1,\qquad f'=H_{p,\rho}-pc_1 H_p,\qquad
 f''=\frac{H_{p,\rho\rho}-pc_1 H_{p,\rho}}{A}=:E_p\le 0.
\]
Extend this affine collar upward by several multiples of~$l$. Since $w/\rho=1+O(\varepsilon)$ there, we may pick a fixed $w$-interval $[w_0,w_*]$ with $w_*,w_*-w_0\asymp l$ that begins inside this collar for all $p\in[0,1]$. Let $\rho_{\mathrm{lin}}(w)$ be the continuation of the affine-collar coordinate map ($d\rho_{\mathrm{lin}}/dw=(A(w_0)-pc_1(w-w_0))^{-1}$), and continue the numerator of $E_p$ along $\rho_{\mathrm{lin}}(w)$ while dividing by the evolving factor $A(w)$, so that $E_p(w)\le 0$ remains well defined and reduces to $F_0''(w)/A(w)$ at $p=0$. Choosing a smooth cutoff $\xi(w)$ increasing from $0$ near $w_0$ to $1$ near $w_*$, we solve for $w\ge w_0$ the system
\begin{align}
 A''&=-\xi\frac{A'f'}{f},\label{loc:ode}\\
 f''&=-\frac{f}{A}A''+(1-\xi)E_p+\xi(1-p)F_0''(w),\nonumber
\end{align}
continuing with $\xi\equiv 1$ for $w\ge w_*$. At $p=1$ the data and coefficients are independent of~$z$ and extend the metric above the central row as well; at $p=0$ one recovers $A\equiv 1$ and $f(w)\equiv F_0(w)$. Writing $D_p=(1-\xi)E_p+\xi(1-p)F_0''\le 0$, the Ricci eigenvalues of $dw^2+A(w)^2 dz^2+f(w)^2 d\vartheta^2$ in the $(w,z,\vartheta)$ directions are
\begin{equation}\label{loc:eigen}
 -\frac{D_p}{f},\qquad -(1-\xi)\frac{A'f'}{Af},\qquad
 -\frac{D_p}{f}-(1+\xi)\frac{A'f'}{Af},
\end{equation}
all of which are nonnegative as long as $A>0$, $f>0$, $A'\le 0$, and $f'>0$; note that the first equation in \eqref{loc:ode} preserves $A'\le 0$.

To control the solution up to $w=3$ together with its $p$-derivatives, rescale $l$ to~$1$ on $[w_0,w_*]$. Relative to the model solution $(1,aw)$, the initial data at $w_0$, the right-hand sides, and their first two $p$-derivatives are all $O(\varepsilon)$, because $\rho_{\mathrm{lin}}(w)/b_l$ stays bounded below away from the polar axis where the link profile is $O(\varepsilon)$-close to the suspension in every derivative order. Smooth dependence on parameters for \eqref{loc:ode} transfers these $O(\varepsilon)$ bounds to $w=w_*$. For $w\ge w_*$, where $\xi\equiv 1$, \eqref{loc:ode} admits the first integrals
\begin{equation}\label{loc:tail}
 A'f=-k_p,\qquad \Bigl(\frac{f'}{A}\Bigr)'=\frac{(1-p)F_0''(w)}{A},\qquad
 k_p\ge 0,\quad |\partial_p^j k_p|\le C\varepsilon\ \ (0\le j\le 2).
\end{equation}
Concavity of $F_0$ and the interior derivative bounds give $\int_{w_*}^\infty|F_0''(w)|\,dw=F_0'(w_*)-F_0'(\infty)\le C\varepsilon$. On any continuation interval $[w_*,W]\subset[w_*,3]$ where $1/2<A<2$ and $c<f/w<C$, integrating \eqref{loc:tail} yields $|A-1|\le C\varepsilon[1+\log(3/l)]$ and $|f'-a|+|f/w-a|\le C\tau$, closing the bootstrap and guaranteeing $f'>0$ up to $w=3$. Setting $X=\sup_{[w_*,3]}|\partial_p A|$ and $Y=\sup_{[w_*,3]}|\partial_p(f/w)|$, differentiating \eqref{loc:tail} in~$p$ gives $|\partial_p(f'/A)|\le C\varepsilon(1+X)$, hence $Y\le C\varepsilon+CX$, while the first equation gives $X\le C\tau(1+Y)$. Absorbing $C\tau$ and differentiating once more in~$p$ yields, uniformly on $w_*\le w\le 3$,
\begin{equation}\label{loc:deriv}
 \sum_{j=1}^2\Bigl(|\partial_p^j A|+
 |\partial_p^j(f/w)|+|\partial_p^j f'|\Bigr)\le C\tau,\qquad
 \Bigl|\frac{wA'}{A}\Bigr|\le C\varepsilon,\qquad \frac{wf'}{f}\ge c.
\end{equation}
On $\delta_1 l\le w\le w_*$ the rescaled collar estimate gives $O(\varepsilon)$ for the same $p$-derivatives, while for $w<\delta_1 l$ the metric is independent of~$p$ and \eqref{loc:f} still gives $wf'/f\ge c$.

Now replace the constant parameter $p$ by an even smooth function $p(z)$ equal to~$1$ on $|z|\le 1/8$ and to~$0$ on $|z|\ge 1/4$, gluing the family $g_{p(z)}$ in the common coordinate~$w$. On $\operatorname{supp}(dp)$, the base metric $dw^2+A(w,z)^2 dz^2$ still has Gaussian curvature $-A_{ww}/A$, while the Hessian $\nabla_B^2 f$ acquires the additional $zz$ and $zw$ entries (in the orthonormal frame)
\[
 A^{-2}\Bigl(f_{zz}-\frac{A_z f_z}{A}\Bigr),\qquad
 A^{-1}\Bigl(f_{zw}-\frac{A_w f_z}{A}\Bigr).
\]
Divided by $f$, these terms are bounded by $C\tau$ and $C\tau/w$, respectively, by \eqref{loc:deriv}, and both vanish identically for $w<\delta_1 l$. Choose an even smooth function $\psi(z)$ supported in $1/10<|z|<3/10$ with $\psi\equiv 1$ on $\operatorname{supp}(dp)$, and define
\[
 v(z,w)=k\psi(z)Q(w),\qquad Q(w)=\sqrt{l^2+w^2}-l,\qquad k=K'\tau.
\]
Then $Q''+Q'/w\asymp(l+w)^{-1}$, $0\le Q\le w$, and $0\le Q'\le 1$. In $\Delta Q$, the $w$- and $\vartheta$-contributions bound $c/(l+w)$ from below, while the $z$-Hessian entry $A_w Q'/A$ is at least $-C\varepsilon/(l+w)$; terms where a derivative hits $\psi$ are $O(1)$ because $Q/w\le 1$, $|A_z/A|+|f_z/f|\le C\tau$, and $w\le 3$. Thus
\[
 \mathcal{L}_g v\succeq \Bigl(\frac{ck\psi}{l+w}-Ck\Bigr)g,\qquad |dv|\le Ck.
\]
Choosing $K'$ large enough for $ck/(l+w)$ to dominate $C\tau/w$ across $w\ge\delta_1 l$ on $\operatorname{supp}(dp)$, the conformal rescaling $e^{-2v}g$ removes the singular $O(\tau/w)$ error and leaves only a bounded curvature error $\Ric\ge -C\tau g$ on $1/10<|z|<3/10$; for $|z|\ge 3/10$ the metric is once again $d\rho^2+dz^2+F_0(\rho)^2 d\vartheta^2$.

On $z\ge 3/10$, extend $B(z)$ smoothly from $b_l$ to $B(z)=z$ for $z\ge 2/3$ across $1/3<z<2/3$, with $B\ge cl$ and $|B'|+|B''|\le C$, and extend evenly to $z\le -3/10$. Pick an even smooth cutoff $0\le\chi_1(z)\le 1$ supported in $3/10<|z|<2/3$ and equal to~$1$ on a neighborhood of $\{|z|\ge 3/10: B''(z)>0\}$. On $|z|\ge 3/10$ and below a fixed small height $c_2>0$ (where $\rho=w$), set
\begin{equation}\label{loc:width}
 \begin{aligned}
 f(z,\rho)&=F(B(z),\rho), & g_B&=d\rho^2+D(z,\rho)^2 dz^2,\\
 D(z,\rho)&=1-K_1\varepsilon\chi_1(z)H(\rho), &
 H(0)&=0,\qquad H'(\rho)=\arsinh\frac{\rho}{\varepsilon cl}.
 \end{aligned}
\end{equation}
Since $\varepsilon|H'|\le C\tau$, we have $D=1+O(K_1\tau)$, while the base curvature is
\[
 K_B=-\frac{D_{\rho\rho}}{D}=
 \frac{K_1\varepsilon\chi_1(z)}{D\sqrt{\rho^2+(\varepsilon cl)^2}}\ge 0.
\]
In the orthonormal frame $(D^{-1}\partial_z,\partial_\rho)$, the Hessian $\nabla_B^2 f$ is the pullback of $\nabla^2 F$ by $\operatorname{diag}(B'/D,1)$ plus the symmetric matrix $M$ with entries
\begin{align}
 M_{11}&=\frac{F_t B''}{D^2}-\frac{D_z F_t B'}{D^3}+\frac{D_\rho}{D}F_\rho,\label{loc:hess}\\
 M_{12}&=-\frac{D_\rho F_t B'}{D^2},\qquad M_{22}=0.\nonumber
\end{align}
Where $B''>0$, we have $\chi_1=1$ and $D_\rho=-K_1\varepsilon H'$; using $\arsinh u\ge c'\min\{u,1\}$ together with \eqref{loc:f}, a fixed large choice of $K_1$ ensures $F_t B''/D^2+(D_\rho/D)F_\rho\le 0$. Where $B''\le 0$, both terms are nonpositive separately. Meanwhile, $|D_z|\le CK_1\varepsilon|\chi_1'|H\le CK_1\varepsilon\rho H'$ and $F_t\le C\varepsilon$ imply $|D_z F_t B'|/(D^3 f)\le CK_1\varepsilon\tau$. For the off-diagonal term, \eqref{loc:f} gives
\[
 \frac{|M_{12}|}{f}\le C K_B H'\sqrt{\rho^2+(\varepsilon cl)^2}
   \min\Bigl\{B^{-1},\frac{\varepsilon}{\rho}\Bigr\}
 \le C\tau K_B,
\]
since the product multiplying $K_B$ is bounded by $C\varepsilon$ for $\rho\le\varepsilon cl$ (using $B\ge cl$) and by $C\varepsilon\log(2/(\varepsilon l))\le C\tau$ for $\rho\ge\varepsilon cl$. Thus $K_B$ absorbs $|M_{12}|/f$ in the base component of \eqref{loc:ric}, while $M_{12}$ drops out of $\Delta_B f=\tr\nabla_B^2 f$, leaving $\Ric\ge -C\tau g$. Along $\rho=0$, $D$ extends evenly and $f$ extends oddly with $f_\rho(z,0)=1$, so the metric remains smooth across the axis.

We next cut $H(\rho)$ off to~$0$ across $[c_2,2c_2]$, which introduces $O(\tau)$ perturbations up to second derivatives at heights where $f\ge c>0$. Finally, in terms of the macroscopic radius $U=\sqrt{z^2+\rho^2}$, we interpolate across $1\le U\le 2$ back to the exterior cone $dU^2+U^2 h$ centered at the origin, using the same angular map $\varphi(\theta)$ as in the cap sectors. Near the axis on $1\le U\le 2$ (where $|z|\ge 2/3$), the two metrics already coincide identically because $B(z)=|z|$ and $\chi_1(z)=0$, so $D\equiv 1$ there. Away from the axis on $1\le U\le 2$, $\rho$ is bounded below and both metrics are $O(\tau)$-close in $C^2$ to the product metric by \eqref{loc:ode}--\eqref{loc:deriv} and Lemma~\ref{tr:frozen}. Thus the annulus $1\le U\le 2$ also incurs at most $-C\tau g$ in Ricci curvature and produces the exact cone $dU^2+U^2 h$ for all $U\ge 2$.

To eliminate all remaining $-C\tau g$ Ricci errors on $U\le 2$ while preserving the inner round collars, we build a global potential $q$. Outside the cap disks we set $q=\rho^2-q_0$ for a constant $q_0$ specified below, understanding $\rho$ to mean $w$ in the region assembled in normal coordinates (or splicing $\rho^2$ and $w^2$ across a collar of width $\asymp l$, where $w/\rho,w_\rho=1+O(\varepsilon)$ and $\rho|w_{\rho\rho}|=O(\varepsilon)$ make their difference $O(\varepsilon l^2),O(\varepsilon l),O(\varepsilon)$ up to two derivatives). For a metric of the form $d\rho^2+D^2 dz^2+f^2 d\vartheta^2$, $\nabla^2(\rho^2)$ is diagonal with eigenvalues $2$, $2\rho D_\rho/D$, and $2\rho f_\rho/f$. Since $|\rho D_\rho/D|\le C\tau$ and $\rho f_\rho/f\ge c$, and since the conformal factors $e^{-2u}$ and $e^{-2v}$ alter $\mathcal{L}_g(\rho^2)$ by at most $O(\varepsilon+\tau)$, $C^2$ comparison across the gluing bands yields
\begin{equation}\label{loc:potential}
 \mathcal{L}_g q\succeq cg,\qquad |dq|\le C\qquad (U\le 2)
\end{equation}
outside the cap disks.

Inside the $j$th cap disk, let $U_j$ denote its local cone radius and let $u_f\asymp l e^{-T}$ be the radius where the neck metric becomes the exact cone $dU_j^2+U_j^2 h$. Set $q\equiv 0$ for $U_j\le 2u_f$, and on $2u_f\le U_j\le 4u_f$ prescribe $dq/dU_j=2U_j\sigma(U_j/u_f)$ for a smooth cutoff $\sigma$ increasing from $0$ to~$1$ and flat near~$2$ and~$4$.

At $U_j=4u_f$ this integrates to $q=U_j^2-q_0$ for a common constant $q_0=O(u_f^2)$. On $[2u_f,4u_f]$ the Hessian eigenvalues of $q(U_j)$ are $q''$, $q'/U_j$, and $q'/U_j$, all nonnegative; since $0\le q'\le 2U_j$, for any small $\nu>0$ the linear term $\mathcal{L}_g(\nu q)\succeq (\nu q'/U_j)g$ dominates $\nu^2(q')^2$ wherever $q'>0$, so $e^{-2\nu q}g$ preserves $\Ric\ge 0$ on $U_j\le 4u_f$.

Across $4u_f\le U_j\le\min\{l/8,\delta_1 l/2\}$ we interpolate from $U_j^2-q_0$ to $\rho^2-q_0$ by a cutoff $\alpha(\log U_j)$. Both $U_j^2$ (for which $\nabla^2 U_j^2=2g$ on the cone) and $\rho^2$ satisfy $\mathcal{L}_g\succeq cg$ here, while $(U_j^2-\rho^2)=O(U_j^2)$ and $|d(U_j^2-\rho^2)|=O(U_j)$, so the cutoff derivatives contribute $O(\|\alpha'\|_\infty+\|\alpha''\|_\infty)$ to $\mathcal{L}_g q$. Because the logarithmic width of $[4u_f,\min\{l/8,\delta_1 l/2\}]$ is $T-O(1)\gg 1$, these cutoff errors are arbitrarily small, extending \eqref{loc:potential} down to $U_j=4u_f$.

Setting $\nu=C_2\tau$ with $C_2$ fixed large and $\tau$ small, the conformal metric $e^{-2\nu q}g$ has $\Ric\ge 0$ throughout $U\le 2$ and equals $g$ identically on $\{U_j\le 2u_f\}$ for every~$j$.

On the outer cone $U\ge 2$, fix $U_b>2$ large enough that another logarithmic cutoff on $2\le U\le U_b$ passes from $\rho^2-q_0$ to $U^2-q_0$ while retaining $\mathcal{L}_g q\succeq\frac{1}{2}cg$ (taking $\nu U_b^2$ small). For $U\ge U_b$, extend the radial exponent $\omega(U)=\nu q(U)$ smoothly so that $U\omega'(U)$ is nondecreasing, agrees with $2\nu U^2$ near $U_b$, and becomes constant equal to $\gamma=C_*\tau<1/2$ by $U=2U_b$ (for example by integrating $4\nu U$ against a cutoff supported in $[U_b,2U_b]$, so $C_*$ depends only on $C_2,U_b$, and that cutoff). Putting $ds_0=e^{-\omega(U)}dU$ and $W=U e^{-\omega(U)}$, differentiation with respect to $s_0$ gives
\[
 W'=1-U\omega'>0,\qquad W''=-e^\omega(U\omega')'\le 0,
\]
so $ds_0^2+W^2 h$ has nonnegative sectional curvatures $-W''/W$ and $(K_h-(W')^2)/W^2$ (as $K_h\ge 1$). For $U\ge 2U_b$, where $W'\equiv 1-\gamma$, shifting to $s=W/(1-\gamma)$ puts the metric into the exact cone form $ds^2+s^2(1-\gamma)^2 h$, starting at $s\in[c,R_*]$ and complete as $s\to\infty$. Since the fiber radius vanishes along the boundary of the orbit half-plane with unit normal derivative and extends smoothly as an odd function of the normal distance, the resulting metric on $\R^3$ is smooth with a semifree $S^1$-action.

On each annulus $l/10\le U_j\le l/5$, the radial line element before conformal rescaling is $dU_j$ and all conformal factors satisfy $e^{-u}e^{-v}e^{-\nu q}\ge 1-C(\varepsilon+\tau)$, so crossing this annulus requires length at least~$cl$. Fix $c_0>0$ small enough that curves of length at most $4c_0$ starting in $(-1/16,1/16)$ cannot reach $|z|=1/10$.

Within these central balls and outside the transition regions $\{U_j\le u_f\}$ (each of diameter $O(l e^{-T})$), the base metric differs from $dz^2+d\rho^2$ by a relative error $O(\varepsilon+\tau)$. For $\rho=O(l)$ the fiber radius differs from $a\rho$ by at most $C\varepsilon l+C\tau\rho$ (using $v(\varphi)=a\sin\varphi+O(\varepsilon)$ and $|\varphi-\theta|\le C\varepsilon$ on the cap sectors, and $F(B,\rho)=a\rho+O(\varepsilon)(B+\rho)$ with $B=O(l)$ on the planar strip), while above the $O(l)$ collar \eqref{loc:tail}--\eqref{loc:deriv} give $|A-1|+|f/w-a|\le C\tau$.

To compare intrinsic lengths with $Y_a$, identify coordinates outside the transition regions and collapse each region $\{U_j\le u_f\}$ (and the corresponding half-ball of radius $O(l e^{-T})$ in $Y_a$) to a point. Because the annuli $\{l/10\le U_j\le l/5\}$ are disjoint, a curve of length $O(s)$ visits at most $C(1+s/l)$ distinct regions; after deleting loops between repeated visits to the same collapsed point, lifting each remaining visit back to the uncollapsed space adds at most $Cl e^{-T}$.

Along any base curve between two points, one can keep the angular variation monotone of total change at most~$\pi$, resetting $\vartheta$ freely whenever the curve hits the axis or a collapsed region and holding $\vartheta$ constant near such resets so that the additive error in the fiber radius at low heights contributes at most $C\varepsilon l$ overall. Thus distances on balls of radius~$s$ agree up to
\[
 C(\varepsilon+\tau)s+C\varepsilon l+C(1+s/l)l e^{-T},
\]
and trimming radial geodesics near the boundary transfers this distortion bound to the closed $s$-balls themselves. Dividing by $s\ge l$ (or by $l$ when $s=Rl$) completes the proof of Proposition~\ref{loc:plug}.
\end{proof}

\section{Iterative construction of the metrics on \texorpdfstring{$S^3$}{S3}}
\label{tr:seam}

Fix the universal constants of Lemma~\ref{tr:neck} and Proposition~\ref{loc:plug} uniformly for $a\in[1/4,1/2]$. Given a large starting index $i_0$ chosen below, define for each integer $i\ge i_0$
\begin{equation}\label{tr:parameters}
 \begin{aligned}
 b_i&=i^{-2},& J_i&=128\log i,&\varepsilon_i&=i^{-128},\\
 m_i&=\lceil \exp(i^{16})\rceil,& l_i&=(16m_i)^{-1},&
 T_i&=C_0(J_i+J_i^2)/b_i.
 \end{aligned}
\end{equation}
In the normalized step-$i$ local model of Proposition~\ref{loc:plug} (which has $m_i$ caps spaced by $l_i$), the inner round slope, uncorrected cone slope, and corrected exterior slope are
\begin{equation}\label{tr:slopes}
 \begin{aligned}
 p_i&=1-2\varepsilon_i+2b_i,\qquad
 \lambda_i=1-2\varepsilon_i+b_i\varepsilon_i^2,\\
 \tau_i&=\varepsilon_i\bigl[1+\log\bigl(2/(\varepsilon_i l_i)\bigr)\bigr],\qquad
 \gamma_i=C_*\tau_i,\qquad q_i=(1-\gamma_i)\lambda_i.
 \end{aligned}
\end{equation}
Notice that $\tau_i=O(i^{-112})$, $\gamma_i=O(i^{-112})$, $T_i=O(i^2\log^2 i)$, and $\varepsilon_i\le b_i^2$. Taking $i_0$ sufficiently large, the reverse neck of Lemma~\ref{tr:neck} applies to the exterior cone of each step-$i$ local model and produces a round collar whose sphere radius has arclength derivative $\sqrt{a_i}\,\sigma_i$, where
\[
 \sigma_i=q_i-b_i(2-\varepsilon_i^2).
\]
Because $q_i$ and $\sigma_i$ are independent of $a_i$, we may set $a_{i_0}=1/4$ and determine $a_i$ recursively by the slope-matching condition
\begin{equation}\label{tr:match}
 \sqrt{a_i}\,\sigma_i=\sqrt{a_{i-1}}\,p_{i-1}\qquad (i>i_0).
\end{equation}
For $i_0$ large, $0<\sigma_i<1<p_{i-1}$ and
\[
 0<\log\frac{p_{i-1}}{\sigma_i}
 \le C(b_{i-1}+b_i+\varepsilon_i+\gamma_i).
\]
Since the right-hand side is summable, choosing $i_0$ large enough for twice this tail sum to be less than $\log 2$ ensures that
\begin{equation}\label{tr:alimit}
 a_i\uparrow a_\infty\in(1/4,1/2),
\end{equation}
keeping every $a_i$ inside $[1/4,1/2]$ throughout the induction.

Let $S_i$ denote the overall scale factor applied to the normalized step-$i$ local model, starting with $S_{i_0}=1$, and set
\begin{equation}\label{tr:phys}
 d_i=S_i l_i,\qquad h_i=d_i e^{-2T_i},\qquad
 t_i=\varepsilon_i h_i,\qquad N_i=\prod_{j=i_0}^i m_j.
\end{equation}
Thus $d_i$ is the physical spacing between adjacent centers within the same block at stage~$i$, $N_i$ is the total number of stage-$i$ centers, and $t_i$ is the excision radius inside each round collar. On the preserved round collar $\varepsilon_i^2 h_i\le r\le h_i$ (where the conformal potential $q$ of Proposition~\ref{loc:plug} vanishes identically), the warping factor satisfies $A(r)=p_i r+c_i$ with $0\le c_i\le C\varepsilon_i^2 h_i$. Excising the open ball $\{r<t_i\}$ leaves a round boundary two-sphere of radius $\sqrt{a_i}(p_i t_i+c_i)\asymp t_i$.

To fill each such boundary component at stage $i+1$, take a normalized step-$(i+1)$ local model, attach the reverse neck of Lemma~\ref{tr:neck} at cone radius $R\in[c,R_*]$, and truncate it inside its final affine round collar at radial coordinate $R e^{T_{i+1}}$, where its sphere radius is $w_{i+1}\in[c e^{T_{i+1}},C e^{T_{i+1}}]$. Rescaling this truncated model by
\[
 S_{i+1}=\frac{\sqrt{a_i}(p_i t_i+c_i)}{w_{i+1}}
\]
matches the sphere radii at the boundary, while \eqref{tr:match} matches their outward/inward radial derivatives; because both collars have affine round warping on open neighborhoods of the seam, identifying their spherical coordinates produces a smooth $S^1$-equivariant Riemannian metric across the join.

\begin{proposition}\label{tr:stages}
Closing off the exterior of stage $i_0$ by a smooth round cap and performing the above replacements inductively yields smooth metrics $g_i$ on $S^3$ ($i\ge i_0$) with $\Ric_{g_i}\ge 0$ and semifree isometric $S^1$-actions, whose scale parameters satisfy
\begin{equation}\label{tr:scales}
 \begin{gathered}
  c t_i e^{-T_{i+1}}\le S_{i+1}\le C t_i e^{-T_{i+1}},\\
  \log(1/d_i)=\log N_i+
   O\biggl(i+\sum_{j=i_0}^{i}(T_j+J_j)\biggr),\qquad
  \frac{N_{i+1}t_{i+1}}{N_i t_i}
       \le C\varepsilon_{i+1}e^{-3T_{i+1}}.
 \end{gathered}
\end{equation}
\end{proposition}

\begin{proof}
At the outer round collar of the initial reverse neck ($i=i_0$), the sphere radius $w(r)$ is affine with $0<w'<1$. We close this end by smoothly decreasing $w'$ to $-1$ over a short interval (keeping $w>0$ and holding $w'$ constant near both ends) and continuing with $w'\equiv -1$ down to $w=0$, which gives a smooth Euclidean tip with nonnegative sectional curvatures $-w''/w$ and $(1-(w')^2)/w^2$. Topologically, both the truncated model and the closing cap are obtained by rotating a half-disk in the orbit half-plane around its boundary diameter on the fixed axis, hence are $3$-balls whose union is $S^3$; each subsequent stage replaces $N_i$ disjoint invariant $3$-balls by invariant $3$-balls, preserving $S^3$, smoothness, $\Ric\ge 0$, and the semifree $S^1$-action.

The two-sided bound on $S_{i+1}$ follows from $\sqrt{a_i}(p_i t_i+c_i)\asymp t_i$ and $w_{i+1}\asymp e^{T_{i+1}}$. Substituting \eqref{tr:phys} gives
\[
 \log(1/S_{i+1})-\log(1/S_i)
 =\log m_i+2T_i+J_i+T_{i+1}+O(1);
\]
summing from $i_0$ to $i-1$ and using $d_i=S_i/(16m_i)$ gives the formula for $\log(1/d_i)$, while substituting $t_{i+1}=\varepsilon_{i+1}S_{i+1}(16m_{i+1})^{-1}e^{-2T_{i+1}}$ and $N_{i+1}=N_i m_{i+1}$ into $S_{i+1}\le C t_i e^{-T_{i+1}}$ gives the final ratio bound in \eqref{tr:scales}.
\end{proof}

\section{The limit space and its singular Cantor set}\label{lm:sec-limit}

Write $M_i=(S^3,g_i)$ for the closed manifold obtained at stage~$i$. Each of the $N_i$ inner round balls awaiting replacement at the next step is indexed by a word of length $i-i_0+1$ whose $j$th letter lies in $\{1,\dots,m_j\}$. Let $L_i=N_i t_i$ be the sum of the excision radii at stage~$i$. By \eqref{tr:phys} and Proposition~\ref{tr:stages},
\begin{equation}\label{lm:tel}
 \frac{L_{i+1}}{L_i}=
 \frac{\varepsilon_{i+1}e^{-2T_{i+1}}}{16}\,
 \frac{S_{i+1}}{t_i}
 \asymp \varepsilon_{i+1}e^{-3T_{i+1}}.
\end{equation}
Each ball removed from $M_i$ has intrinsic diameter at most $2t_i$, while the rescaled step-$(i+1)$ model glued in its place has intrinsic diameter at most $Ct_i$: indeed, prior to rescaling by $S_{i+1}$, the reverse neck has radial length $O(e^{T_{i+1}})$ and the bounded interior of the local model inside its outer collar has diameter $O(1)$, so rescaling yields $O(S_{i+1}e^{T_{i+1}})=O(t_i)$.

\begin{lemma}\label{lm:quot}
Let $Z$ and $Z'$ be compact length spaces containing isometric open subsets with $k$ corresponding boundary components, such that the $k$ complementary closed regions in $Z$ and in $Z'$ all have intrinsic diameter at most~$u$. If each of the $k$ closed regions (together with its boundary) is collapsed to a distinct point, the two induced length metrics on the common quotient space coincide, and the natural correspondence between $Z$ and $Z'$ over this quotient has distortion at most~$ku$.
\end{lemma}

\begin{proof}
By definition of the quotient length metric, the distance between two points in the quotient is the infimum of the total lengths of finite sequences of exterior curves connecting successive collapsed points. Omitting all intermediate segments between the first and last visits to any collapsed point does not increase total length and leaves a sequence visiting each of the $k$ collapsed points at most once. Bridging each visited region by an intrinsic path inside $Z$ or $Z'$ (including when an endpoint lies in one of the regions) adds at most $u$ per region, so original distances in both $Z$ and $Z'$ lie between the quotient distance and the quotient distance plus~$ku$.
\end{proof}

Applying Lemma~\ref{lm:quot} to the passage from $M_i$ to $M_{i+1}$ gives $\dGH(M_i,M_{i+1})\le CL_i$. Since $\sum_{i\ge i_0}L_i<\infty$ by \eqref{lm:tel}, $(M_i)$ is Cauchy in the Gromov--Hausdorff metric and converges to a compact geodesic metric space $(X,d)$ of diameter at most~$D$. Moreover, a fixed open set of volume $v_0>0$ inside the initial closing cap remains untouched at all stages, so Bishop--Gromov volume comparison on $M_i$ yields uniform noncollapsing:
\[
 \Vol_{g_i}\bigl(B_1(y)\bigr)\ge D^{-3}\Vol_{g_i}\bigl(B_D(y)\bigr)
 \ge D^{-3}v_0\qquad\text{for all }y\in M_i.
\]

To track the singular locus in the limit, fix a stage $i\ge i_0$. In every later manifold $M_j$ ($j>i$), each of the $N_i$ excised stage-$i$ balls is replaced by a modified compact region; applying Lemma~\ref{lm:quot} step by step to the intrinsic length metric of one such region bounds its intrinsic diameter in $M_j$ by
\begin{equation}\label{lm:fib}
 Ct_i+C\sum_{r>i}\frac{N_r}{N_i}t_r\le C' t_i,
\end{equation}
because at step $r$ only $N_r/N_i$ surgeries take place inside that single stage-$i$ region and the series converges rapidly by \eqref{lm:tel}. Let $Q_i$ be the length quotient obtained by collapsing those $N_i$ closed regions to a finite set $P_i$ of $N_i$ marked points. By Lemma~\ref{lm:quot}, $Q_i$ does not depend on $j\ge i$, and there are compatible surjective $1$-Lipschitz projections $M_j\to Q_i$ ($j\ge i$) and $Q_{i+1}\to Q_i$. Realizing $M_j\to X$ inside a common compact ambient space and passing to a diagonal limit produces compatible surjective $1$-Lipschitz maps $\pi_i:X\to Q_i$.

For each $\alpha\in P_i$, the fiber $K_\alpha=\pi_i^{-1}(\alpha)$ is nonempty and compact, and satisfies $\diam K_\alpha\le C' t_i$: indeed, in $Q_i$ the remaining marks $P_i\setminus\{\alpha\}$ lie at positive distance from~$\alpha$, so $M_j$-representatives of points in $K_\alpha$ have images converging to $\alpha$ and can be joined to the filled region at $\alpha$ by short exterior lifts of length $o(1)$ as $j\to\infty$, passing \eqref{lm:fib} to the limit. Each stage-$(i+1)$ fiber is contained in the corresponding stage-$i$ fiber. Setting
\[
 E=\bigcap_{i\ge i_0}\ \bigcup_{\alpha\in P_i} K_\alpha,
\]
each infinite address $\underline{\alpha}=(\alpha_i)_{i\ge i_0}$ determines a nested intersection $\bigcap_i K_{\alpha_i}$ of nonempty compact sets with diameters $O(t_i)\to 0$, hence a unique point of~$E$, and distinct prefixes separate at the first stage where they disagree. Since addresses agreeing through stage~$i$ lie within $C' t_i$ in $X$, this bijection from $\prod_{j\ge i_0}\{1,\dots,m_j\}$ onto $E$ is a homeomorphism, so $E$ is a Cantor set.

Similarly, $(X,d)$ identifies with the inverse limit of $(Q_i)$ because $\pi_i:X\to Q_i$ distorts distances by at most $C N_i t_i\to 0$. As each $Q_i$ inherits an isometric $S^1$-action fixing $P_i$ and acting semifreely on the smooth exterior, with a free action off the inherited fixed axis, these compatible actions induce a continuous isometric $S^1$-action on $X$ that fixes $E$ pointwise.

Finally, if $x\in X\setminus E$, then $d_{Q_i}(\pi_i(x),P_i)=\delta>0$ for some~$i$; any curve of length less than $2r$ ($r<\delta/5$) starting in $B_r(\pi_i(x))$ avoids $P_i$, so $B_r(\pi_i(x))$ is isometric to an unchanged smooth open ball in $M_i$ and hence to $B_r(x)\subset X$. Thus $X\setminus E$ is a smooth Riemannian $3$-manifold on which $S^1$ acts smoothly and semifreely.

\section{Tangent cones at points of \texorpdfstring{$E$}{E}}\label{lm:sec-tan}

Fix $x\in E$ and follow its infinite address; write $o_i\in M_i$ for the center of the corresponding stage-$i$ round cap prior to the excision at step~$i$. By \eqref{lm:fib}, any representative of $x$ in $M_j$ ($j>i$) lies within $C' t_i$ of the boundary of that excised ball and may be paired with $o_i$ at additive error $O(t_i)$. Throughout the proof below, balls are endowed with the restricted ambient metric; note that a minimizing geodesic between two points of $B_R$ stays inside $B_{3R}$, and an additive Gromov--Hausdorff approximation on $B_{R+\delta}$ restricts to one on $\overline{B}_R$ by radial geodesic retraction.

\begin{proposition}\label{lm:tans}
For every $x\in E$, as $i\to\infty$ one has pointed Gromov--Hausdorff convergence
\begin{align}
 (X,h_i^{-1}d,x)
 &\longrightarrow C\bigl(S^2(\sqrt{a_\infty})\bigr),
 \label{lm:round}\\
 (X,d_i^{-1}d,x)
 &\longrightarrow \R\times C\bigl(S^1_{2\pi a_\infty}\bigr),
 \label{lm:split}
\end{align}
where the basepoint on the right-hand side is the cone vertex in \eqref{lm:round} and lies on the singular axis in \eqref{lm:split}.
\end{proposition}

\begin{proof}
Fix $R\ge 1$. For \eqref{lm:round}, recall from Proposition~\ref{loc:plug}(1) that any curve leaving the annulus $d_i/10\le U\le d_i/5$ has length at least $cd_i$. Since $h_i/d_i=e^{-2T_i}\to 0$, for large~$i$ the ball $B_{3Rh_i}(x)$ in $X$ (and its counterpart in $M_i$) cannot exit this region, so no other stage-$i$ replacement ball is encountered. Lemma~\ref{lm:quot} and \eqref{lm:fib} therefore bound the Gromov--Hausdorff distance between $h_i^{-1}B_{3Rh_i}(x)\subset X$ and $h_i^{-1}B_{3Rh_i}(o_i)\subset M_i$ by $O(t_i/h_i)=O(\varepsilon_i)\to 0$.

In $M_i$, the metric around $o_i$ is $dr^2+a_i A(r)^2 g_{S^2(1)}$ all the way up to $r=h_i e^{T_{1,i}/8}$, where $T_{1,i}=C_0 J_i/b_i\to\infty$. On $\varepsilon_i^2 h_i\le r\le h_i$ we have $A(r)=p_i r+O(\varepsilon_i^2 h_i)$ with $p_i=1-2\varepsilon_i+2b_i\to 1$, and on $h_i\le r\le h_i e^{T_{1,i}/8}$ we have $|A'(r)-1|\le C(b_i+\varepsilon_i)\to 0$, while the cap $\{r\le\varepsilon_i^2 h_i\}$ has rescaled radius $O(\varepsilon_i^2)$. Thus $h_i^{-1}A(h_i s)\to s$ uniformly on $[0,4R]$. Because any two points on $S^2(1)$ are joined by an arc of length at most~$\pi$, a uniform error in the spherical warping factor changes path lengths by at most $\pi$ times that error, and since $a_i\to a_\infty$ we obtain \eqref{lm:round}. (One could equivalently rescale at $\sqrt{t_i h_i}$, which stays strictly inside the affine round collar $\varepsilon_i^2 h_i\le r\le h_i$.)

For \eqref{lm:split}, the distance from any cap center $o_i$ to the end transition region $|z|\ge 1/10$ of the stage-$i$ local model is at least $c S_i$, so in $d_i$-units it is at least $c/l_i\to\infty$. Within a ball of radius $3Rd_i$, any curve of length at most $9Rd_i$ can visit at most $C_R$ distinct stage-$i$ transition regions because passing from one to another crosses a disjoint annulus $\{d_i/10\le U\le d_i/5\}$ of width at least $cd_i$ (which remains intact in $Q_i$). Comparing both $M_i$ and $X$ directly over $Q_i$ by Lemma~\ref{lm:quot} and \eqref{lm:fib} therefore yields a rescaled discrepancy of at most $C_R t_i/d_i=C_R\varepsilon_i e^{-2T_i}\to 0$. On $M_i$ itself, Proposition~\ref{loc:plug}(3) shows that $d_i^{-1}\overline{B}_{Rd_i}(o_i)$ lies within $C_R(\varepsilon_i+\tau_i+e^{-T_i})\to 0$ of the $R$-ball in $Y_{a_i}=\R\times C(S^1_{2\pi a_i})$, uniformly across all $m_i$ positions in the row. Letting $i\to\infty$ and using $a_i\to a_\infty$ gives \eqref{lm:split}.
\end{proof}

To conclude that $M_1(X)=E$, observe that $S^2(\sqrt{a_\infty})$ has diameter $\pi\sqrt{a_\infty}<\pi$, so by the law of cosines on $C\bigl(S^2(\sqrt{a_\infty})\bigr)$ no two points at unit distance from the vertex lie at distance~$2$ from each other; hence no geodesic line passes through the vertex, giving $\rk\bigl(C(S^2(\sqrt{a_\infty}))\bigr)=0$. Conversely, $\R\times C(S^1_{2\pi a_\infty})$ visibly splits off $\R$, and cannot split off $\R^2$ because $2\pi a_\infty<\pi<2\pi$ makes its singular locus one-dimensional rather than at least two-dimensional; thus its splitting rank is~$1$. Since $X\setminus E$ is smooth, every point outside $E$ has unique tangent cone $\R^3$, so $M_1(X)=E$ and $\mathcal{S}_0=\emptyset$.

\section{Hausdorff dimension and logarithmic gauge measures}\label{lm:sec-dim}

\begin{proposition}\label{lm:dim}
The Cantor set $E$ satisfies $\dimH E=1$, and for every $A\ge 0$ its Hausdorff measure with respect to the gauge $g_A(r)=r\bigl(1+\log(1/r)\bigr)^A$ ($0<r<1$) vanishes. In particular, $\HH^1(E)=0$.
\end{proposition}

\begin{proof}
Equip $\prod_{j\ge i_0}\{1,\dots,m_j\}$ with the uniform product probability measure and push it forward under the address homeomorphism to a Borel probability measure $\mu$ on~$E$, so each stage-$i$ cylinder $E\cap K_\alpha$ ($\alpha\in P_i$) has measure $1/N_i$. If $x,y\in E$ have distinct stage-$i$ prefixes, then any path joining them must exit the unchanged annulus $\{d_i/10\le U\le d_i/5\}$ around the stage-$i$ ball containing~$x$ (whether the addresses of $x$ and $y$ first differ at stage~$i$ or at an earlier stage), which forces $d(x,y)\ge cd_i$.

By Bishop--Gromov comparison in dimension three, the manifolds $M_j$ are uniformly metric doubling, and this doubling constant passes to~$X$. A metric ball $B_r(z)\subset X$ of radius $r\le d_i$ can therefore meet at most a bounded number $C$ of distinct $cd_i$-separated stage-$i$ cylinders, so for $d_{i+1}\le r\le d_i$ we have $\mu(B_r(z))\le C/N_i$. Now \eqref{tr:parameters} and \eqref{tr:scales} give
\[
 \log(1/d_{i+1})=\log N_{i+1}+O\biggl(i+\sum_{j=i_0}^{i+1}(T_j+J_j)\biggr),
\]
where $\log N_i\sim \frac{1}{17}i^{17}$, $\log m_{i+1}=O(i^{16})$, and $\sum_{j\le i+1}(T_j+J_j)=O(i^3\log^2 i)$. Consequently $\log N_i/\log(1/d_{i+1})\to 1$ as $i\to\infty$. Given any $s\in(0,1)$, for all sufficiently small $r$ (choosing $i$ with $d_{i+1}\le r\le d_i$) we obtain $\mu(B_r(z))\le C/N_i\le d_{i+1}^s\le r^s$, so the mass distribution principle yields $\dimH E\ge s$, hence $\dimH E\ge 1$.

For the upper bound, at each stage~$i$ the $N_i$ sets $\{K_\alpha:\alpha\in P_i\}$ cover $E$ with $\diam K_\alpha\le C' t_i$. By \eqref{lm:tel} and $T_j\asymp i^2\log^2 i$ ($j\asymp i$), we have $\log(N_i t_i)\le -ci^3\log^2 i$ for large~$i$, whereas $\log(1/t_i)=O(i^{17})$. Thus for any fixed $A\ge 0$,
\[
 \sum_{\alpha\in P_i} g_A(\diam K_\alpha)
 \le C_A N_i t_i\bigl(1+\log(1/t_i)\bigr)^A \longrightarrow 0
 \qquad\text{as }i\to\infty,
\]
proving that the $g_A$-Hausdorff measure of $E$ is zero; taking $A=0$ gives $\HH^1(E)=0$ and $\dimH E\le 1$.
\end{proof}

\section{Approximation by metrics of positive Ricci curvature}
\label{main:positive}

\begin{corollary}
The limit space $X$ of Theorem~\ref{main:construction} also arises as the noncollapsed Gromov--Hausdorff limit of smooth $S^1$-invariant metrics of strictly positive Ricci curvature on $S^3$.
\end{corollary}

\begin{proof}
At any finite stage~$i$, in the terminal closing cap of Proposition~\ref{tr:stages} we may choose the round warping profile $w$ so that $w''<0$ and $|w'|<1$ simultaneously on a nonempty open interval; on the corresponding open band in $M_i$, both sectional curvatures $-w''/w$ and $(1-(w')^2)/w^2$ are strictly positive. Evolve $g_i$ for a short time $t\in[0,\delta_i]$ under Hamilton's Ricci flow $\partial_t g=-2\Ric_g$ \cite{Ham}. We recall the strong maximum principle argument from \cite[\S 9]{Ham} showing that $\Ric_{g(t)}>0$ for all $t\in(0,\delta_i]$.

In an orthonormal frame evolving by Uhlenbeck's trick, if $\lambda_1\le\lambda_2\le\lambda_3$ denote the eigenvalues of $\Ric_{g(t)}$ at a spacetime point and $e_1$ is a unit eigenvector for $\lambda_1$, the zero-order reaction term in $(\partial_t-\Delta)\Ric(e_1,e_1)$ equals
\[
 2K_{12}\lambda_2+2K_{13}\lambda_3
 =\lambda_1(\lambda_2+\lambda_3)+(\lambda_2-\lambda_3)^2,
\]
which is nonnegative whenever $\lambda_1=0$. Hamilton's tensor maximum principle first implies $\Ric_{g(t)}\ge 0$ for all $t\in[0,\delta_i]$.

Next, choose a smooth nonzero function $0\le u_0\le\lambda_1(\cdot,0)$ supported in the open set where $\Ric_{g_i}>0$, and solve the linear heat equation $\partial_t u=\Delta_{g(t)}u$ with $u(\cdot,0)=u_0$. By the scalar strong maximum principle, $u(\cdot,t)>0$ everywhere on $S^3$ for $t\in(0,\delta_i]$. At a putative first contact point and unit eigenvector $e_1$ for $\Ric_{g(t)}-u g(t)\ge 0$, we have $\lambda_1=u\ge 0$, so the displayed reaction term remains nonnegative and the tensor maximum principle yields $\Ric_{g(t)}\ge u(\cdot,t)g(t)>0$. Isometry invariance and short-time uniqueness of the Ricci flow preserve the semifree $S^1$-action.

Choosing $t=\tau_i^*\in(0,\delta_i]$ small enough at each stage~$i$ that $e^{-2/i}g_i\le g_i(\tau_i^*)\le e^{2/i}g_i$, the uniform diameter bound $\diam(S^3,g_i)\le D$ implies $\dGH\bigl((S^3,g_i),(S^3,g_i(\tau_i^*))\bigr)\to 0$, so $(S^3,g_i(\tau_i^*))\to X$. Finally, any unit ball for $g_i(\tau_i^*)$ contains the $g_i$-ball of radius $e^{-1/i}$, whose $g_i(\tau_i^*)$-volume is at least $e^{-3/i}\Vol_{g_i}B_{e^{-1/i}}(p)\ge e^{-6/i}v$ by Bishop--Gromov comparison, giving a uniform positive lower volume bound.
\end{proof}

\section{Products with flat tori}
\label{product:section}

Taking Riemannian products of the three-dimensional space $X$ with flat tori yields counterexamples in every dimension $n\ge 3$.

\begin{corollary}\label{product:cor}
For every integer $n\ge3$, there is a compact noncollapsed Ricci limit space $X_n$ of dimension $n$, obtained from smooth metrics of nonnegative Ricci curvature on $S^3\times\mathbb T^{n-3}$, and a compact subset $F_n\subset X_n$ such that
\[
 \dimH F_n=n-2,\qquad \HH^{n-2}(F_n)=0.
\]
At each point of $F_n$ there are tangent cones of Euclidean splitting ranks $n-3$ and $n-2$. In particular,
\[
 F_n\subset\widehat{\mathcal S}_{n-3}(X_n),\qquad
 \dimH\widehat{\mathcal S}_{n-3}(X_n)\ge n-2>n-3,
\]
which contradicts Conjecture~2.16 of \cite{Naber} at $k=n-3$.
\end{corollary}

\begin{proof}
The case $n=3$ is Theorem~\ref{main:construction}, with $\mathbb T^0$ interpreted as a point. Let $m=n-3\ge1$ and fix a flat metric $h$ on $\mathbb T^m$. Set
\[
 G_i=g_i\oplus h,\qquad X_n=X\times\mathbb T^m,
 \qquad F_n=E\times\mathbb T^m,
\]
using the usual square-sum product distance. The product formula for the Ricci tensor gives $\Ric_{G_i}\ge0$, and the diameters remain uniformly bounded. Moreover,
\[
 B_{1/\sqrt2}^{g_i}(p)\times B_{1/\sqrt2}^{h}(t)
 \subset B_1^{G_i}(p,t).
\]
Bishop--Gromov comparison and Theorem~\ref{main:construction} give
$\Vol_{g_i}B_{1/\sqrt2}(p)\ge2^{-3/2}v$.
The corresponding torus-ball volume has a fixed positive lower bound. Thus the product sequence is noncollapsed. Taking products of Gromov--Hausdorff approximations with the identity on the torus proves
$(S^3\times\mathbb T^m,G_i)\to X_n$.

At a fixed point $t\in\mathbb T^m$, all rescalings of the torus converge to $(\R^m,0)$. Along the two sequences of scales supplied by Theorem~\ref{main:construction}, the tangent cones at $(x,t)\in F_n$ are consequently
\begin{equation}\label{product:cones}
 \R^m\times C\bigl(S^2(\sqrt{a_\infty})\bigr),
 \qquad
 \R^{m+1}\times C\bigl(S^1_{2\pi a_\infty}\bigr).
\end{equation}
Their ranks are exactly $m$ and $m+1$. Indeed, their sets of metric singular points are respectively $\R^m\times\{o\}$ and $\R^{m+1}\times\{o\}$, since $a_\infty<1$. If either cone split off an additional Euclidean direction, translations along that larger Euclidean factor would carry a singular point through an isometric copy of $\R^{m+1}$ or $\R^{m+2}$ inside its singular set. This contradicts the dimension of that set. The displayed product decompositions give the matching lower bounds for the ranks.

We next determine $\dimH F_n$ and $\HH^{n-2}(F_n)$. Section~\ref{lm:sec-dim} provides, for every $s\in(0,1)$, a probability measure $\mu_s$ on $E$ with
$\mu_s(B_r(x))\le C_s r^s$ for sufficiently small $r$.
Normalized volume $\nu$ on the fixed flat torus satisfies $\nu(B_r(t))\le C r^m$. Since a product-metric ball is contained in the product of the factor balls,
\[
 (\mu_s\times\nu)(B_r(x,t))\le C_s' r^{s+m}.
\]
The mass distribution principle gives $\dimH F_n\ge s+m$; letting $s\uparrow1$ gives $\dimH F_n\ge m+1$.

For the reverse estimate, use the stage-$i$ cover of $E$ from Section~\ref{lm:sec-dim}: it has $N_i$ members of diameter at most $Ct_i$, with $N_it_i\to0$. The fixed torus can be covered by at most $C_m t_i^{-m}$ sets of diameter at most $C_m t_i$. Taking products gives a cover $\{U\}$ of $F_n$ satisfying
\[
 \sum (\diam U)^{m+1}
 \le C_m' N_i t_i^{-m}t_i^{m+1}=C_m' N_it_i\longrightarrow0.
\]
Hence $\HH^{m+1}(F_n)=0$ and $\dimH F_n\le m+1$. Finally, the first cone in \eqref{product:cones} fails to split off $\R^{m+1}$ at every point of $F_n$. Any exceptional set in the conjecture for $k=m$ must therefore contain $F_n$, whose dimension is $m+1$.
\end{proof}

\begin{remark}
Corollary~\ref{product:cor} provides a counterexample at the stratum index $k=n-3$ in each dimension $n\ge 3$, while for $n\ge 4$ the product metrics $G_i$ have zero Ricci curvature along the torus factor. Whether counterexamples exist for the remaining indices $0\le k<n-3$, or under strictly positive Ricci curvature in dimensions $n\ge 4$, is not addressed by this product construction.
\end{remark}

\end{document}